\documentclass[11pt,a4paper,twoside]{article}

\usepackage[notext]{kpfonts}
\usepackage{baskervald}
\usepackage[T1]{fontenc}
\usepackage[utf8]{inputenc}
\usepackage{lmodern}
\usepackage{microtype}
\usepackage[a4paper,margin=30mm,headheight=14pt]{geometry}
\usepackage{amsmath,amssymb,amsthm,mathtools}
\usepackage{tikz-cd}
\usepackage{enumitem}
\setlist[enumerate]{label=(\roman*)}
\usepackage{fancyhdr}
\usepackage{mathtools}
\usepackage{comment}
\usepackage{xcolor}
\usepackage[colorlinks=true,linkcolor=blue!55!black,citecolor=blue!55!black,
            urlcolor=blue!55!black, backref=page]{hyperref}

\newcommand{\ZZ}{\mathbb Z}
\newcommand{\CC}{\mathbb C}
\newcommand{\QQ}{\mathbb Q}
\newcommand{\Aut}{\operatorname{Aut}}
\newcommand{\Fix}{\operatorname{Fix}}
\newcommand{\ord}{\operatorname{ord}}

\newcommand{\q}{\mathsf{q}}  

\renewcommand{\top}{\mathrm{top}}
\newcommand{\low}{\mathrm{low}}
\newcommand{\Mot}{\mathsf{Mot}}

\theoremstyle{plain}
\newtheorem{theorem}{Theorem}[section]

\newtheorem{proposition}[theorem]{Proposition}
\newtheorem{lemma}[theorem]{Lemma}
\newtheorem{corollary}[theorem]{Corollary}
\theoremstyle{remark}

\newtheorem{definition}[theorem]{Definition}
\numberwithin{equation}{section}

\title{\textbf{On the Hodge conjecture for hyper-K\"ahler varieties of generalized Kummer type of dimension not divisible by 4}}
\author{Salvatore Floccari, Lie Fu}
\date{ }

\begin{document}

\maketitle

\begin{abstract}
    Our recent work \cite{FloccariFu-HodgeConjectureKummer-EvenCase} proves the Hodge conjecture for powers of hyper-K\"ahler varieties of generalized Kummer type of dimension divisible by 4. Based on loc.~cit., we present here a short proof of the Hodge conjecture for powers of hyper-K\"ahler varieties of generalized Kummer type of dimension not divisible by 4. This result has already been proved by Wen and Wen \cite{WenWen-HodgeConjKummer-Odd}. Our proof is conceptual and geometric, which allows to avoid technical computations.
\end{abstract}

\renewcommand{\thefootnote}{}
\null\footnotetext{S.F.\ is supported by the ERC Advanced Grant SYZYGY and the ERC Advanced Grant TameHodge. L.F.\ is supported by the University of Strasbourg Institute for Advanced Study (USIAS), by Institut Universitaire de France (IUF), by the Agence Nationale de la Recherche (ANR) under projects ANR-20-CE40-0023 and ANR-24-CE40-4098.

}
\renewcommand{\thefootnote}{\arabic{footnote}}

\small{\tableofcontents}

\section{Introduction}
This paper is a natural continuation of our recent work \cite{FloccariFu-HodgeConjectureKummer-EvenCase}.
We proved the following theorem in loc.~cit., confirming \cite[Conjecture 1.1]{FloccariFu-HodgeConjectureKummer-EvenCase}:  
    \begin{theorem}[{\cite[Theorem 1.2]{FloccariFu-HodgeConjectureKummer-EvenCase}}]
    \label{thm:HCeven}
    Let $K$ be a smooth projective hyper-K\"ahler variety of $\mathrm{Kum}^n$-type, for some $n\geq 2$ \emph{even}, and let $J$ denote the third intermediate Jacobian of $K$. Then $K$ is motivated by $J$, in the category of homological motives.
\end{theorem}
    Since the Hodge conjecture holds for $J$ and all of its powers \cite{markman2019monodromy, floccari25, FloccariFu-HodgeConjectureWeilFourfolds, vangeemenRapagnetta}, we deduced the following result by invoking \cite{Ara06}:
    
\begin{corollary}[{\cite[Corollary 1.3]{FloccariFu-HodgeConjectureKummer-EvenCase}}]
    Let $K$ be a hyper-K\"ahler variety of generalized Kummer type of dimension divisible by 4.
    The Hodge conjecture holds for $K$ and all of its powers.
\end{corollary}

For hyper-K\"ahler varieties of $\mathrm{Kum}^n$-type with odd $n$, the Hodge conjecture was proved for $n=3$ in \cite{floccariHCKum3}. Recently, Xueqing Wen and Yaoxiong Wen {\cite{WenWen-HodgeConjKummer-Odd}} managed to extend the argument in \cite{FloccariFu-HodgeConjectureKummer-EvenCase} to dimensions not divisible by 4:
\begin{theorem}
\label{thm:HCodd}
    Let $n$ be \emph{odd}. A $\mathrm{Kum}^n$-type  hyper-K\"ahler variety $K$ is motivated by its intermediate Jacobian $J$. Consequently, the Hodge conjecture holds for powers of such hyper-K\"ahler varieties.
\end{theorem}
The proof of Theorem \ref{thm:HCodd} in \cite{WenWen-HodgeConjKummer-Odd} has four ingredients: 
\begin{enumerate}
    \item[(i)] the proof strategy and the parity-independent results in \cite{FloccariFu-HodgeConjectureKummer-EvenCase} (recollected in Section \ref{sec:Reduction}); 
    \item[(ii)] a direct generalization to higher dimensions of a topological argument for generalized Kummer sixfolds from \cite{floccariHCKum3} (compare to Section \ref{sec:ProofSurjectivity}); 
    \item[(iii)] a computation of local intersection numbers involving Brian{\c c}on varieties using torus-equivariant localization method;
    \item[(iv)] the standard conjecture for $K$ established in \cite{foster4d, Donovan-Wang-Zhang--DequivalenceKummer}.
\end{enumerate}
Given our previous works \cite{floccariHCKum3, FloccariFu-HodgeConjectureKummer-EvenCase}, it is natural that (i), (ii) and (iv) enter the proof. The point (iii), however, is a novel input in \cite{WenWen-HodgeConjKummer-Odd} and involves technical computations (\cite[Section 3.2]{WenWen-HodgeConjKummer-Odd}). 

The purpose of this paper is to give a simple and entirely conceptual proof of Theorem \ref{thm:HCodd}. Especially, we accomplish (iii) via a direct geometric argument (see Section \ref{sec:LocalIntersectionNumber}) without equivariant localization computation.

\medskip
\noindent  \textbf{Disclaimer.}
As far as we know, the first proof of the Hodge conjecture for $\mathrm{Kum}^n$-type hyper-K\"ahler varieties with odd $n$ was found, digested, and elegantly presented by Xueqing Wen and Yaoxiong Wen \cite{WenWen-HodgeConjKummer-Odd} with assistance of AI. There exist other AI proofs claimed in the public domain, but those we are aware of mainly consist of unreadable slops, which we safely ignore. The purpose of this note is to share an alternative proof that we found, which hopefully will shed some new light on the subject, given its simplicity. Obviously, we do not claim any originality for the result.

\medskip
\noindent  \textbf{AI disclosure.}  
This paper is written entirely by the authors. Our proof was found without using AI, but was \textit{after} the preprint \cite{WenWen-HodgeConjKummer-Odd} was released. 

\medskip
\noindent \textbf{Acknowledgments.}
We thank Claire Voisin for her encouragement in this puzzling time.

\section{Recollection from our previous work and reduction steps}
\label{sec:Reduction}
In this section, we recall the general proof strategy established in \cite{FloccariFu-HodgeConjectureKummer-EvenCase} for $\mathrm{Kum}^n$-type varieties (which applies to both even $n$ and odd $n$ cases) and use results in  \cite{FloccariFu-HodgeConjectureKummer-EvenCase} to reduce the proof of Theorem \ref{thm:HCodd} to an explicit topological statement on a generalized Kummer variety (Proposition~\ref{prop:Surjectivity}), which we show in Section \ref{sec:ProofSurjectivity}. We follow closely the notation in loc.~cit.

\subsection{Set-up}
Let $n\geq 2$ be an integer. We always set $N=n+1$ in this paper. 
Let $K$ be a hyper-K\"ahler manifold of $\mathrm{Kum}^n$-type. 
Let $\Aut_0(K)$ be its group of automorphisms acting trivially on $H^2(K, \QQ)$ and let $\Gamma\coloneqq \Gamma_{N}$ be the subgroup of $\Aut_0(K)$ consisting of automorphisms acting trivially on $H^3(X, \QQ)$ in addition. By \cite{HassettTschinkel} and \cite{boissiere2011higher},
\[\Aut_0(K) \simeq (\ZZ/(n+1)\ZZ)^{4} \rtimes \ZZ/2\ZZ;\]
\[\Gamma_N \simeq (\ZZ/(n+1)\ZZ)^{4} .\]
As in \cite{FloccariFu-HodgeConjectureKummer-EvenCase}, using the natural $\Gamma_N$-action on $H^*(K,\CC)$, we have the isotypic decomposition:
\begin{equation}
    H^*(K,\CC)=\bigoplus_{\chi\in \widehat{\Gamma_N}}H^*(K,\CC)_{\chi},
\end{equation}
where $\widehat{\Gamma_N}$ is the group of characters of $\Gamma_N$.

For any divisor $d|N$, define the rational sub-Hodge structure  $S_d^*(K)$ of $H^*(K,\QQ)$ such that 
\begin{equation}
    S_d^*(K)\otimes_{\QQ} \CC= \bigoplus_{\ord(\chi)=d}H^*(K,\CC)_{\chi},
\end{equation}
where the right-hand side is the sum of all the isotypic summands indexed by characters of $\Gamma_N$ with order \textit{exactly} $d$. We have shown in \cite[Theorem 2.3]{FloccariFu-HodgeConjectureKummer-EvenCase} that this gives rise to a decomposition of Hodge structures
 \begin{equation}
 \label{eqn:IsotypicDecompsition-homological}
     H^*(K,\QQ)=\bigoplus_{d|N}S^*_d(K),
 \end{equation}
 with $S_d^i(K)=0$ except $2(N-\frac{N}{d})\leq i\leq 2(N+\frac{N}{d}-2)$.
 Note that $S_1^*(K)=H^*(K,\QQ)^{\Gamma_N}$ is the invariant part of the cohomology.
 
 Since the projector defining the subspace $S_d^*(K)$ is a $\QQ$-linear combination of the classes of graphs of automorphisms in $\Gamma_N$, the decomposition \eqref{eqn:IsotypicDecompsition-homological} is motivic, meaning that it is the realization of a decomposition in the category of homological motives $\Mot$:
  \begin{equation}
 \label{eqn:IsotypicDecompsition-motive}
     \mathsf h(K)=\bigoplus_{d|N} \mathsf s_d(K),
 \end{equation}

 \subsection{Reduction to algebraicity of canonical Hodge classes}
As in \cite{FloccariFu-HodgeConjectureKummer-EvenCase}, denote the non-zero summand with lowest (resp.~highest) degree in $S_d^*$ by
\begin{equation}
\label{eqn:LowTopDegree}
    S_d^{\low}(K)\coloneqq S_d^{2(N-\frac{N}{d})}(K); \quad\quad
    S_d^{\top}(K) \coloneqq S_d^{2(N+\frac{N}{d}-2)}(K).
\end{equation}
They are both  spanned by canonical Hodge classes (i.e.~cohomology classes that remain Hodge when parallel transported to any member in the deformation family). The main contribution of this paper is to give a simple proof of the following result for $N$ even\footnote{The case where $N$ is odd is indeed a key step in \cite{FloccariFu-HodgeConjectureKummer-EvenCase}.}. 

\begin{theorem}[Algebraicity of canonical Hodge classes]
\label{thm:Algebraicity}
    For any $d~|~N$, the space $ S_d^{\top}(K)$ is spanned by algebraic classes. 
\end{theorem}

The Hodge conjecture for $K$ can be deduced as a consequence of Theorem \ref{thm:Algebraicity}, combined with several results proved in \cite{FloccariFu-HodgeConjectureKummer-EvenCase} and the standard conjecture established for $K$, which we collect as follows:

\begin{enumerate}
    \item[(a)] (Invariant part {\cite[Theorem 2.1]{FloccariFu-HodgeConjectureKummer-EvenCase}}) The invariant part of the motive of $K$  is motivated by the intermediate Jacobian $J$:
    \begin{equation}
        \mathsf s_1(K)=\mathsf{h}(K)^{\Gamma_{N}} \in \langle \mathsf h(J)\rangle^{\otimes}_{\Mot}
    \end{equation}
    \item[(b)] (Cup-product {\cite[Theorem 2.6]{FloccariFu-HodgeConjectureKummer-EvenCase}}) For any divisor $d$ of $N$, the cup-product map $S_{1}^{\ast}(K)\otimes S_d^{\ast}(K) \to S_d^{\ast}(K)$ induces a surjection 
    \begin{equation}
    \label{eqn:SurjectionCupProduct}
        S_1^{\ast}(K)\otimes S_d^{\mathrm{low}}(K)\twoheadrightarrow S_d^{\ast}(K).
    \end{equation}
    \item[(c)] (Standard conjecture\footnote{The statement for the standard conjecture is only implicit in \cite{Donovan-Wang-Zhang--DequivalenceKummer}. In \cite{Donovan-Wang-Zhang--DequivalenceKummer}, the authors constructed Fourier--Mukai equivalences between hyper-K\"ahler varieties of Kummer type with Fourier--Mukai kernel given by stable vector bundles. This implies the Lefschetz standard conjecture by Foster \cite[Theorem 1.8]{foster}. See \cite[Proposition 4.3]{WenWen-HodgeConjKummer-Odd}.} {\cite{foster4d, Donovan-Wang-Zhang--DequivalenceKummer}}) The inverse Lefschetz operator (for any ample divisor) on $H^*(K,\QQ)$ is induced by algebraic cycles.
\end{enumerate}

\begin{proof}[Theorem \ref{thm:Algebraicity} implies Theorem \ref{thm:HCodd}]
In fact, the parity of $n$ does not play a role and the argument applies to any integer $n>1$.
Assume that $S_d^{\top}(K)$ is spanned by algebraic classes.
Applying the inverse Lefschetz operator, which is algebraic by the standard conjecture (see (c) above),  to $S_d^{\top}(K)$, we get that $S_d^{\low}(K)$ is spanned by algebraic classes. Let us denote by $\mathsf s_d^{\low}$ the corresponding motive of Hodge--Tate type. Therefore, \eqref{eqn:SurjectionCupProduct} gives a splitting surjective morphism in $\Mot$:
\[\mathsf s_1(K) \otimes \mathsf s_d^{\low}(K) \twoheadrightarrow \mathsf s_d(K).\]
Therefore, $$\mathsf s_d(K)\in \langle \mathsf s_1(K) \rangle^{\otimes}_{\Mot}\subset \langle \mathsf h(J)\rangle^{\otimes}_{\Mot},$$
where the last inclusion uses (a) above. Varying $d$ among all divisors of $N$ and combining with \eqref{eqn:IsotypicDecompsition-motive}, we conclude that $\mathsf h(K)\in \langle \mathsf h(J)\rangle^{\otimes}_{\Mot}$. The assertion on the Hodge conjecture follows by combining with the fact that the Hodge conjecture holds for all powers of $J$ \cite{markman2019monodromy, floccari25}.
\end{proof}

\subsection{Reduction to a topological statement}

It remains to prove Theorem \ref{thm:Algebraicity} for $N=n+1$ an even number (it is proved in \cite[Theorem 8.1]{FloccariFu-HodgeConjectureKummer-EvenCase} when $N$ is odd).
Set $$N=2m.$$
Consider the special case where $K=K^n(A)$ is the $n$-th generalized Kummer variety associate to an abelian surface $A$ (see \cite{beauville1983varietes}).
By \cite{boissiere2011higher}, we have canonical identifications  $$\Aut_0(K)=A[N]\rtimes \{\pm 1\}; \quad\quad \Gamma_N=A[N].$$ 
For any $\tau\in A[m]$, the fixed locus of the involution $(\tau, -1)\in \Aut_0(K) \setminus\Gamma_N$ has a unique component of maximal dimension, denoted by  $Z_{\tau}$, which is the Zariski closure inside $K^n(A)$ of the following locus
\begin{equation}
    \left\{\xi=\{x_1, \tau-x_1, x_2, \tau-x_2, \cdots, x_m, \tau-x_m\}\in A^{[N]}~\mid~ x_i\in A,\quad\xi \text{ is reduced } \right\}
\end{equation}
By \cite{KMO}, $Z_{\tau}$ is a hyper-K\"ahler manifold of $\mathrm{K3}^{[m]}$-type and its has codimension $N-2$ in $K=K^n(A)$. There are $m^4$ many such involutions $\{(\tau, -1)\}$ and hence $m^4$ such submanifolds $\{Z_{\tau}\}$. 

For any $d~|~N$, let $\mathsf p_d\colon H^*(K, \QQ)\twoheadrightarrow S_d^{*}(K)$ be the projection onto the isotypic summand. As mentioned above, the projector $\mathsf p_d$ is induced by an algebraic cycle (a linear combination of graphs of elements in $\Gamma_N$). 
For any $\tau\in A[m]$, consider the following composition
\begin{equation}
\label{eqn:phi-d-tau}
    \phi_{d, \tau}\colon H^{\frac{2N}{d}}(Z_{\tau}, \QQ)\xrightarrow{i_{\tau, *}} H^{2(N-2+\frac{N}{d})}(K, \QQ) \xrightarrow{\mathsf p_d} S^{\top}_d(K),
\end{equation}
where the first map is the push-forward along the closed immersion
$i_\tau\colon Z_{\tau}\hookrightarrow K^n(A)$, and the second map arrives indeed at the top degree by \eqref{eqn:LowTopDegree}.

Our central claim is the following surjectivity result, which will be proved in Section \ref{sec:ProofSurjectivity}.
\begin{proposition}
\label{prop:Surjectivity}
Let $N=n+1$ be an even integer. Let the notation be as above.
     For any divisor $d$ of $N$, the following homomorphism is surjective:
    \begin{equation}
    \label{eqn:Phi-d}
        \Phi_d\colon \bigoplus_{\tau\in A[m]} H^{\frac{2N}{d}}(Z_{\tau}, \QQ) \xrightarrow{\sum_{\tau} \phi_{d, \tau}} S_d^{\top}(K^n(A)),
    \end{equation}
    where $\Phi_d$ is the homomorphism whose restriction to the summand $H^{\frac{2N}{d}}(Z_{\tau}, \QQ)$ is the map $\phi_{d, \tau}$ defined in \eqref{eqn:phi-d-tau}.
\end{proposition}

Now the key observation is that Proposition~\ref{prop:Surjectivity} makes sense for any deformation $K$ of $K^n(A)$ and it is a topological statement thanks to Hassett--Tschinkel \cite{HassettTschinkel}. 
We can now conclude Theorem~\ref{thm:Algebraicity} (for $n$ odd), hence also Theorem~\ref{thm:HCodd}, as follows:

\begin{proof}[Proposition~\ref{prop:Surjectivity} implies Theorem~\ref{thm:Algebraicity}]
Let $n$ be odd and let $K$ be an arbitrary $\mathrm{Kum}^n$-type variety. Choose a smooth family $\mathscr{K}\to B$ of $\mathrm{Kum}^n$-type varieties containing both $K$ and $K^n(A)$ as fibers. By \cite{HassettTschinkel}, $\Aut_0$ and $\Gamma_N$ form local systems of groups, hence the components of maximal dimension of the fixed loci of involutions deforming $(\tau, -1)$ also form smooth deformation families $\left\{\mathscr{Z}_{j}\right\}_{j=1}^{m^4}$. The surjectivity of the homomorphism \eqref{eqn:Phi-d}, being a topological property, does not depend on the choice of fiber. Therefore, Proposition~\ref{prop:Surjectivity} implies that for $K$, there is an algebraic correspondence (given as the sum of compositions of closed immersions $Z_j\hookrightarrow K$ and $\mathsf p_d$) inducing the following surjective map:
     \begin{equation}
        \Phi_d\colon \bigoplus_{j=1}^{m^4} H^{\frac{2N}{d}}(Z_j, \QQ) \twoheadrightarrow S_d^{\top}(K).
    \end{equation}
Therefore, to conclude that all classes in $S_d^{\top}(K)$ are algebraic, it suffices to show that the Hodge conjecture holds for $Z_j$, for any $j$.
This is already contained in \cite{floccari25}. Indeed, \cite[Theorem 1.2]{floccari25} establishes the Hodge conjecture for all powers of the K3 surface $S_K$ associated with $K$, hence for all varieties motivated by $S_K$. Note that $Z_j$ is a smooth projective moduli space of stable objects on $S_K$ (see for example  \cite[Proposition 5.6]{floccari25}), hence $Z_j$ is motivated by $S_K$ by \cite{Bue18}.
\end{proof}

\section{A local intersection number}
\label{sec:LocalIntersectionNumber}
In this section, we compute a local intersection number that is needed in Section \ref{sec:ProofSurjectivity}. Our proof should be compared with \cite[Section 3.2]{WenWen-HodgeConjKummer-Odd}.

Let $S$ be a smooth algebraic surface. For any integer $k>0$,
let $S^{[k]}$ the Hilbert scheme of length-$k$ subschemes on $S$, which is a smooth variety of dimension $2k$.
Recall the rank-$k$ \textit{tautological} bundle on $S^{[k]}$:
\begin{equation}
\label{eqn:DefinitionO[k]}
    \mathcal{O}_S^{[k]}\coloneqq \varpi_*\mathcal{O}_{\mathcal{Z}_k},
\end{equation}
where $\mathcal{Z}_k\subset S^{[k]}\times S$ is the universal subscheme and $\varpi\colon \mathcal{Z}_k\to S^{[k]}$ is the natural projection. The fiber of $\mathcal{O}_S^{[k]}$ at $\xi\in S^{[k]}$ is $\Gamma(\mathcal{O}_\xi)$.

Recall that the point-varying \textit{Brian{\c c}on variety} $B^k\subset S^{[k]}$ is by definition 
\begin{equation}
    B^k\coloneqq \{\xi\in S^{[k]}~|~\operatorname{supp}(\xi) \text{ is one point}\}=(S^{[k]}\times_{S^{(k)}} S)_{\mathsf{red}},
\end{equation}
where in the fiber product, $S^{[k]}\to S^{(k)}$ is the Hilbert--Chow morphism and  $S\to S^{(k)}$ is the small diagonal embedding.

\begin{lemma}
    \label{lemma:SecondTopChernTaut}
    The Chern classes of $\mathcal{O}_S^{[k]}$ satisfy the following:
    \begin{enumerate}
        \item $c_k(\mathcal{O}_S^{[k]})=0$\ ;
        \item $(-1)^{k-1}k c_{k-1}(\mathcal{O}_S^{[k]})=[B^k]$ in $H^{2(k-1)}(S^{[k]}, \QQ)$. 
    \end{enumerate}
\end{lemma}
\begin{proof}
    The vanishing of the top Chern class $c_k$ is clear, since by definition \eqref{eqn:DefinitionO[k]}, $\mathcal{O}_S^{[k]}$ admits a nowhere vanishing section.
    In fact, all the Chern classes of $\mathcal{O}_S^{[k]}$ are computed in terms of the Nakajima operators by M. Lehn in \cite[Theorem 4.6]{Lehn-ChernClassTautologicalSheaves}:
    \begin{equation}
    \label{eqn:LehnFormulaChernClassTaut}
        \sum_{k\geq 0} c(\mathcal{O}_S^{[k]}) = \exp \left(\sum_{j\geq 1} \frac{(-1)^{j-1}}{j}\q_j(1_S)\right) |0\rangle ,
    \end{equation}
    where $1_S\in H^0(S)$ is the fundamental class of $S$. Recall that the Nakajima operator $\q_j(1_S)$ increases the cohomological degree by $2(j-1)$ and increases the number of points by $j$. Therefore, 
    for $c_{k-1}(\mathcal{O}_S^{[k]})$, in the expansion of the right-hand side of \eqref{eqn:LehnFormulaChernClassTaut}, only one Nakajima operator $\q_k(1_S)$ can contribute to $c_{k-1}(\mathcal{O}_S^{[k]})$, yielding:
    \begin{equation}
        c_{k-1}(\mathcal{O}_S^{[k]})=\frac{(-1)^{k-1}}{k}\q_k(1_S) |0\rangle.
    \end{equation}
    To conclude, it suffices to see that by definition, $\q_k(1_S)=[B^k]$.
\end{proof}

Let $f$ be an involution of $S$ with only isolated fixed point. Assume that $k=2m>0$ is an even integer. 
Define $Z$ as the following Zariski closure in the Hilbert scheme $S^{[k]}$:
\begin{equation}
\label{eqn:DefinitionZ}
    Z\coloneqq \overline{\left\{\xi=\{x_1, f(x_1), x_2, f(x_2), \cdots, x_m, f(x_m)\}\in S^{[k]}~\mid~ x_i\in S,\quad\xi \text{ is reduced } \right\}}.
\end{equation}
Choose a fixed point $P\in \Fix(f)$. Define $Z'$ as the following Zariski closure in $S^{[k+1]}$:
\begin{equation}
    Z'\coloneqq \overline{\left\{\xi'=\{x_1, f(x_1), x_2, f(x_2), \cdots, x_m, f(x_m), P\}\in S^{[k+1]}~\mid~ x_i\in S,\quad\xi' \text{ is reduced } \right\}}.
\end{equation}
$Z$ and $Z'$ are both irreducible of dimension $N=2m$.

Define the incidence subvariety $T$ in the nested Hilbert scheme $S^{[k, k+1]}$ as
\begin{equation}
    T \coloneqq \left\{ (\xi, \xi') \in S^{[k, k+1]}~\mid~ \xi\in Z,\quad\xi'\in Z' \right\}.
\end{equation}
We have the following correspondence diagram, where $p$ and $q$ are natural birational morphisms sending $(\xi, \xi')\in T$ to $\xi$ and to $\xi'$ respectively:
\[
\begin{tikzcd}
  & T \arrow[dl, "p"'] \arrow[dr, "q"]\\
  Z \arrow[rr, dashed, "-\sqcup \{P\}"'] && Z' 
\end{tikzcd}
\]
This correspondence is also a resolution of the birational map $Z\dashrightarrow Z'$ sending $\xi\in Z$, whose support avoids $P$, to $\xi'\coloneqq \xi\sqcup \{P\}$.

At any point $(\xi, \xi')\in T$, the short exact sequence $0\to \mathcal{I}_\xi/\mathcal{I}_{\xi'}\to \mathcal{O}_{\xi'}\to \mathcal{O}_{\xi}\to 0$, or rather the induced short exact sequence of global sections, gives rise to a short exact sequence of vector bundles on $T$:
\begin{equation}
\label{eqn:SESonNested}
    0\to L\to q^*\mathcal{O}_S^{[k+1]}|_{Z'} \to p^*\mathcal{O}_S^{[k]}|_{Z}\to 0.
\end{equation}
where $L$ is a line bundle on $T$ whose fiber at $(\xi, \xi')$ is $\Gamma(\mathcal{I}_\xi/\mathcal{I}_{\xi'}).$
In fact, by \cite[Eq.(11)]{Lehn-ChernClassTautologicalSheaves}, $$L\simeq \mathcal{O}_{S^{[k, k+1]}}(-E)|_T,$$ where $E$ is the exceptional divisor of the birational morphism $S^{[k, k+1]} \to S^{[k]}\times S$ which is the blow-up along the universal subscheme $\mathcal{Z}_k$. Define $D_P$ as the following divisor on $Z$:
\begin{equation}
\label{eqn:Divisor}
    D_P:= p_*(E|_T).
\end{equation}
Consequently, $p_*(c_1(L^\vee))=D_P$. Geometrically, the divisor $D_P$ parametrizes subschemes as in \eqref{eqn:DefinitionZ} whose support contains $P$. One of the crucial geometric observations in \cite{floccariHCKum3} on the 6-dimensional case is to make use of this divisor. Naturally, this divisor also played an important role in \cite{WenWen-HodgeConjKummer-Odd}. However, in both \cite{floccariHCKum3} and \cite{WenWen-HodgeConjKummer-Odd}, the computations involving this divisor turn out to be quite technical. The following lemma allows us to greatly simplify the argument and avoid heavy computation. 

\begin{lemma}
    Let $k$ be an even number. Let the notation be as above. We have the following equality of intersection numbers\footnote{We could have assumed the surface $S$ to be proper so that the intersection number is defined by integration along the fundamental classes of proper varieties $Z$ and $S^{[k+1]}$. However, the properness is not needed here once we use Fulton's refined intersection product. Indeed, the intersection has a proper support, namely, the Bria{\c c}on variety $B^{k+1}_P$ of subschemes entirely supported at the chosen point $P$.}:
    \begin{equation}\label{eqn:InductionIntersectionNumber}
        \int_Z [B^k]|_Z \cdot [D_P] = \frac{k}{k+1} \int_{S^{[k+1]}}[B^{k+1}]\cdot [Z'].
    \end{equation}
\end{lemma}
\begin{proof}
The short exact sequence \eqref{eqn:SESonNested} implies 
\[q^*c(\mathcal{O}_S^{[k+1]}|_{Z'})=c(L)\cdot p^*(c(\mathcal{O}_S^{[k]}|_{Z})).\]
Lemma \ref{lemma:SecondTopChernTaut}(i) gives 
\[q^*c_k(\mathcal{O}_S^{[k+1]}|_{Z'})=c_1(L)\cdot p^*(c_{k-1}(\mathcal{O}_S^{[k]}|_{Z})).\]
Use Lemma \ref{lemma:SecondTopChernTaut}(ii), we have the following equality in $H^{2k}(T,\QQ)$:
\[q^*\bigg(\frac{(-1)^{k}}{k+1}[B^{k+1}]|_{Z'}\bigg)=c_1(L)\cdot p^*\bigg(\frac{(-1)^{k-1}}{k}[B^{k}]|_{Z}\bigg).\]
Taking degree, combined with projection formula and the fact that $c_1(L)|_Z=-E|_T$, we conclude.
\end{proof}

\begin{corollary}
\label{cor:IntersectionNumberDivisor}
    Let $k$ be an even number as above, then the intersection number \[\int_Z [B^k]|_Z \cdot [D_P]= \pm k,\] where the sign is determined by $k$.
\end{corollary}
\begin{proof}
    Since $k+1$ is an odd number, the intersection number on right-hand side of \eqref{eqn:InductionIntersectionNumber} is computed (up to a sign) in \cite[Corollary 8.9]{FloccariFu-HodgeConjectureKummer-EvenCase} ($Z'$ in this paper is denoted by $W$ in loc.~cit.):
    \[\int_{S^{[k+1]}}[B^{k+1}]\cdot [Z']=\pm (k+1).\]
    Putting this into \eqref{eqn:InductionIntersectionNumber} allows to conclude.
\end{proof}

\section{Proof of Proposition~\ref{prop:Surjectivity}}
\label{sec:ProofSurjectivity}
In this section, we prove the crucial topological result Proposition~\ref{prop:Surjectivity}. We fix an abelian surface $A$, an odd integer $n$, and a divisor $d$ of $N=n+1=2m$. We write $K=K^n(A)$. 

The map $\Phi_d$ in \eqref{eqn:Phi-d} is the composition :
\begin{equation}
\label{eqn:PhidSurj}
  \Phi_d\colon   \bigoplus_{\tau\in A[m]} H^{\frac{2N}{d}}(Z_{\tau}, \QQ) \xrightarrow{\sum_{\tau} i_{\tau, *}} H^{2(N-2+\frac{N}{d})}(K, \QQ) \xrightarrow{\mathsf p_d} S^{\top}_d(K),
\end{equation}
where the first map is push-forward via closed immersions on each summand.
To show its surjectivity, it is equivalent to show the injectivity of its transpose, which is the following by Poincar\'e duality:
\begin{equation}
\label{eqn:TransposeInjective}
  S^{\low}_d(K)\hookrightarrow  H^{2(N-\frac{N}{d})}(K, \QQ)  \xrightarrow{\sum_{\tau} i^*_{\tau}}\bigoplus_{\tau\in A[m]} H^{2(N-\frac{N}{d})}(Z_{\tau}, \QQ),
\end{equation}
where the first map is the natural inclusion of isotypic summand (note that the lowest degree of $S^{*}_d(K)$ is indeed $2(N-\frac{N}{d})$ as in \eqref{eqn:LowTopDegree}), and the second map is the pull-back/restriction map on each summand via closed immersions $i_\tau\colon Z_{\tau}\hookrightarrow K$.

Recall the following construction from \cite[Definition 8.2]{FloccariFu-HodgeConjectureKummer-EvenCase}:
\begin{definition}[generalized Brian{\c c}on variety]
    Let $d$ be a divisor of $N$ as above. For any torsion point $\theta\in A[d]$, we define 
    \begin{equation}
        B^d_{\theta}\coloneqq \left\{\xi\in A^{[N]}~|~ \operatorname{supp}(\xi)= d[x_1]+\dots+d[x_{N/d}] \text{ and } \sum_{i=1}^{N/d} x_i =\theta \in A\right\},
    \end{equation}
    where for a point $x\in A$, the notation $[x]$ stands for the associated 0-cycle.
    $B^d_{\theta}$ is an irreducible subvariety of dimension $2(N/d-1)$.
\end{definition}

By \cite[Lemma 8.3]{FloccariFu-HodgeConjectureKummer-EvenCase}, $S^{\low}_d(K)$ in \eqref{eqn:TransposeInjective} is a subspace of the vector space generated by the classes of generalized Brian{\c c}on varieties:
\[S^{\low}_d(K)\subset \mathcal{B}^d:=\operatorname{Span}_{\QQ}\{[B^d_{\theta}]\}\subset H^{2(N-N/d)}(K,\QQ).\]
Therefore, in order to show \eqref{eqn:TransposeInjective} is injective, it is enough to show the following stronger result:
\begin{proposition}
    \label{prop:Injectivity}
    Let $N=2m$ be an even number and $d$ be a divisor of $N$ as above. 
    The sum of restriction maps is injective: 
    \begin{equation}
\label{eqn:InjectiveOnBd}
 \sum_{\tau} i^*_{\tau} \colon \mathcal{B}^d \longrightarrow\bigoplus_{\tau\in A[m]} H^{2(N-\frac{N}{d})}(Z_{\tau}, \QQ),
\end{equation}
where $i_\tau\colon Z_\tau\hookrightarrow K$ is the natural closed immersion.
\end{proposition}
\begin{proof}
    Denote by $\pi\colon A^{[N]}\to A^{(N)}$ the Hilbert--Chow morphism. By abuse of notation, we denote also by $\pi$ all the natural morphisms from $Z_\tau$ or $K$ to $A^{(N)}$.
    We separate into two cases.\\
    
    \noindent\textbf{Case 1  : $N/d$ is even}. Hence $d|m$. For any $\tau\in A[m]$, define the following closed subvariety in $A^{(N)}$:
    \begin{equation}
        \Sigma_{\tau}\coloneqq \left\{d([x_1]+[\tau-x_1]+\dots+[x_{m/d}]+[\tau-x_{m/d}])~|~  x_i \in A\right\}
    \end{equation}
    Note that $\dim (\Sigma_\tau)=N/d$.
    
    We \textbf{claim} that in $H^{2(N-{N/d})}(A^{(N)}, \QQ)$, we have:
    \begin{equation}
    \label{eqn:KeyIntersection}
        \pi_*(i_\tau^*[B^d_\theta])=
        \begin{cases}
           c_\tau[\Sigma_{\tau}] & \text{if } \frac{m}{d}\tau=\theta,\\
            0 & \text{if } \frac{m}{d}\tau\neq\theta,
        \end{cases}
    \end{equation}
    for some non-zero constant $c_\tau\neq 0$.
    Indeed, it is easy to see that when $\frac{m}{d}\tau\neq\theta$, the image $\pi(B^d_{\theta}\cap Z_{\tau}) \subset \pi(B^d_{\theta})\cap \pi(Z_{\tau})$ has dimension strictly smaller than $N/d$, hence the push-forward in cohomology is zero, and when $\frac{m}{d}\tau = \theta$,  the image $\pi(B^d_{\theta}\cap Z_{\tau})$ has a unique irreducible component of dimension $N/d$, namely $\Sigma_\tau$, and all the other irreducible components have strictly smaller dimensions.
    
    To prove the Claim \eqref{eqn:KeyIntersection}, it remains to see that the multiplicity $c_\tau$ is non-zero. This follows essentially from \cite[Proposition 8.11]{FloccariFu-HodgeConjectureKummer-EvenCase}; we give the complete proof for convenience.
    Let $f$ be the involution on $A$ sending $x$ to $\tau-x$. For a generic point $d([x_1]+[\tau-x_1]+\dots+[x_{m/d}]+[\tau-x_{m/d}])$ in $\Sigma_\tau$, we can choose disjoint open neighborhoods $U_1, U_1', \cdots, U_{m/d}, U'_{m/d}$ in $A$ of the points $x_1, \tau-x_1, \cdots, x_{m/d}, \tau-x_{m/d}$ respectively, such that the involution $f$ identifies $U_j$ with $U_j'$. Then the the multiplicity $c_\tau$ is nothing but the following intersection number taken inside the variety $\prod_{j=1}^{m/d} (U_j^{[d]}\times U_j'^{[d]})$, 
    \[\prod_{j=1}^{m/d} (B^d_0\times B^d)\cdot \Gamma_{f^{[d]}},\]
    where $B^d_0\subset U_j^{[d]}$ is the  Brian{\c c}on variety in $U_j^{[d]}$ parameterizing subschemes supported at the given point $x_j$, $B^d\subset U_j'^{[d]}$ is the point-varying Brian{\c c}on variety in $U_j'^{[d]}$, and $\Gamma_{f^{[d]}}$ is the graph of the isomorphism $f^{[d]}\colon U_j^{[d]}\xrightarrow{\simeq} U_j'^{[d]}$ induced by the isomorphism $U_j\xrightarrow[\simeq]{f} U_j'$.
    For each $1\leq j\leq m/d$, we have
    \[
    \int_{U_j^{[d]}\times U_j'^{[d]}} (B^d_0\times B^d)\cdot \Gamma_{f^{[d]}}=\int_{(\CC^2)^{[d]}\times (\CC^2)^{[d]}} (B^d_0\times B^d)\cdot \Delta=(-1)^{d-1}d
    \]    
    by \cite[Theorem 8.10]{FloccariFu-HodgeConjectureKummer-EvenCase}. Taking product over all $j=1, \cdots, m/d$, we obtain that 
    \[c_\tau=((-1)^{d-1}d)^{m/d}\neq 0.\]
    The Claim \eqref{eqn:KeyIntersection} is proved. 
    
    Now let a class $\alpha\in \mathcal{B}^d$ be in the kernel of the map \eqref{eqn:InjectiveOnBd} (hence $i_\tau^*(\alpha)=0$ for all $\tau$), write
    \[\alpha=\sum_{\theta\in A[d]}\lambda_{\theta}[B^d_{\theta}],\]
    with $\lambda_{\theta}\in \QQ$. We need to show that all the coefficients $\lambda_{\theta}$ are 0. For any $\theta\in A[d]$, by the surjectivity of $A[m]\xrightarrow{\times \frac{m}{d}} A[d]$, there exists $\tau\in A[m]$ with $\theta=\frac{m}{d}\tau$. By Claim \eqref{eqn:KeyIntersection}, 
    \[0=\pi_*(i_\tau^*\alpha)=\lambda_{\theta}c_\tau[\Sigma_{\tau}].\]
    This implies that $\lambda_{\theta}=0$, since $c_\tau\neq 0$ and $[\Sigma_\tau]$, being an effective cycle in the projective variety $A^{(N)}$, is non-zero in $H^*(A^{(N)}, \QQ)$. 
    Consequently $\alpha=0$. This proves that \eqref{eqn:InjectiveOnBd} is injective in Case 1.

    \medskip
    \noindent\textbf{Case 2  : $N/d$ is odd}. Hence $d$ is even. Write $N/d=2s+1$.
    For any $\tau'\in A[N]$, define the following closed subvariety in $A^{(N)}$:
    \begin{equation}
        \Omega_{\tau'}\coloneqq \left\{d([x_1]+[2\tau'-x_1]+\dots+[x_s]+[2\tau'-x_{s}]+[\tau'])~|~  x_i \in A\right\}
    \end{equation}
    Note that $\dim (\Omega_{\tau'})=2s=\frac{N}{d}-1$.

    We specialize the situation considered in Section \ref{sec:LocalIntersectionNumber} to $S=A$, $k=N$, $f=f_{\tau'}$ is the involution on $A$ sending $x$ to $2\tau'-x$, and $P=\tau'\in \Fix(f_{\tau'})$. Then $Z=Z_{2\tau'}$ and the divisor $D_{\tau'}$ as is defined in \eqref{eqn:Divisor}. Geometrically, 
    \begin{equation}
        D_{\tau'}= \left\{\xi\in Z_{2\tau'}~|~ \tau'\in \operatorname{supp}(\xi)  \right\}.
    \end{equation}

    We \textbf{claim} that in $H_{4s}(A^{(N)}, \QQ)$, we have:
    \begin{equation}
    \label{eqn:KeyIntersection2}
        \pi_*(i_{2\tau'}^*([B^d_\theta])\cdot D_{\tau'})=
        \begin{cases}
           c'_{\tau'}[\Omega_{\tau'}] & \text{if } (2s+1)\tau'=\theta,\\
            0 & \text{if } (2s+1)\tau'\neq\theta,
        \end{cases}
    \end{equation}
    for some non-zero constant $c'_{\tau'}\neq 0$.
    Indeed, it is easy to see that when $(2s+1)\tau'\neq\theta$, the image $\pi(B^d_{\theta}\cap Z_{2\tau'}\cap D_{\tau'}) \subset \pi(B^d_{\theta})\cap \pi(Z_{2\tau'})\cap \pi(D_{\tau'})$ has dimension strictly smaller than $2s$, hence the push-forward in cohomology is zero, and when $(2s+1)\tau'= \theta$,  the image $\pi(B^d_{\theta}\cap Z_{2\tau'}\cap D_{\tau'})$ has a unique irreducible component of dimension $2s$, namely $\Omega_{\tau'}$, and all the other irreducible components have strictly smaller dimensions. 

    To show the Claim \eqref{eqn:KeyIntersection2}, it remains to check that the multiplicity $c'_{\tau'}$ is non-zero. As in Case 1, for a generic point $d([x_1]+[2\tau'-x_1]+\dots+[x_{s}]+[2\tau'-x_{s}]+[\tau'])$ in $\Omega_{\tau'}$, we can take disjoint open neighborhoods $U_0, U_1, U_1', \cdots, U_{s}, U'_{s}$ in $A$ of the points $\tau', x_1, 2\tau'-x_1, \cdots, x_{s}, 2\tau'-x_{s}$ respectively, such that the involution $f_{\tau'}$ preserves $U_0$ and identifies $U_j$ with $U_j'$ for $j>0$. 
    
    Specialize Section \ref{sec:LocalIntersectionNumber} to $S=U_0$, $k=d$ (which is again even), $f=f_{\tau'}|_{U_0}$, and $P=\tau'\in \Fix(f)$. Denote the main component of the induced involution on $U_0^{[d]}$ by $Z^{\operatorname{loc}}$ and the divisor $D^{\operatorname{loc}}\coloneqq D_{P}$ as in \eqref{eqn:Divisor}.
    Then the the multiplicity $c'_{\tau'}$ is the following intersection number taken inside the variety $Z^{\operatorname{loc}}\times \prod_{j=1}^{s} (U_j^{[d]}\times U_j'^{[d]})$, 
    \[(B^{d}|_{Z^{\operatorname{loc}}}\cdot D^{\operatorname{loc}})\times \prod_{j=1}^{s} (B^d_0\times B^d)\cdot \Gamma_{f^{[d]}},\]
    where as before $B^d_0$ is the  Brian{\c c}on variety parameterizing subschemes supported at the given point, $B^d$ is the point-varying Brian{\c c}on variety, and $\Gamma_{f^{[d]}}$ is the graph of the isomorphism $f^{[d]}\colon U_j^{[d]}\xrightarrow{\simeq} U_j'^{[d]}$.

    By Corollary \ref{cor:IntersectionNumberDivisor}, 
    \[\int_{Z^{\operatorname{loc}}}B^{d}|_{Z^{\operatorname{loc}}}\cdot D^{\operatorname{loc}}=\pm d.\]
    As shown in Case 1 using \cite[Theorem 8.10]{FloccariFu-HodgeConjectureKummer-EvenCase}, we have for each $1\leq j\leq s$, 
    \[
    \int_{U_j^{[d]}\times U_j'^{[d]}} (B^d_0\times B^d)\cdot \Gamma_{f^{[d]}}=(-1)^{d-1}d.
    \]    
    Taking product, we obtain that 
    \[c'_{\tau'}=\pm d^{s+1}\neq 0.\]
    The Claim \eqref{eqn:KeyIntersection2} is proved. 

   Now for any $\alpha\in \mathcal{B}^d$ in the kernel of the map \eqref{eqn:InjectiveOnBd} (hence $i_{2\tau'}^*(\alpha)=0$ for all $\tau'\in A[N]$), write
    \[\alpha=\sum_{\theta\in A[d]}\lambda_{\theta}[B^d_{\theta}],\]
    with $\lambda_{\theta}\in \QQ$. We need to show $\lambda_{\theta}=0$. For any $\theta\in A[d]$, since $A[N]\xrightarrow{\times (2s+1)} A[d]$ is surjective, there exists $\tau'\in A[N]$ with $\theta=(2s+1)\tau'$. By Claim \eqref{eqn:KeyIntersection2}, 
    \[0=\pi_*(i_{2\tau'}^*(\alpha)\cdot D_{\tau'})=\lambda_{\theta}c'_{\tau'}[\Omega_{\tau'}].\]
    This implies that $\lambda_{\theta}=0$, since $c'_{\tau'}\neq 0$ and $[\Omega_{\tau'}]$, being an effective cycle in $A^{(N)}$, is non-zero in $H^*(A^{(N)}, \QQ)$. 
    Consequently $\alpha=0$. This proves that \eqref{eqn:InjectiveOnBd} is injective in Case 2.
\end{proof}

\begin{proof}[Proof of Theorem \ref{thm:HCodd}]
    Proposition \ref{prop:Injectivity} being proved, we deduce that \eqref{eqn:TransposeInjective} is injective. By taking transpose, \eqref{eqn:PhidSurj} (which is the same as \eqref{eqn:Phi-d}) is surjective, thus Proposition \ref{prop:Surjectivity} is proved. As as established in Section \ref{sec:Reduction}, Proposition \ref{prop:Surjectivity} implies Theorem \ref{thm:Algebraicity}, which implies Theorem \ref{thm:HCodd}.
\end{proof}

\addcontentsline{toc}{section}{References}
\bibliographystyle{alpha} 
\bibliography{References}{}

\medskip \medskip

\noindent Salvatore Floccari\\
\noindent{Humboldt-Universit\"at zu Berlin, Germany}\\
\medskip \noindent{\texttt{salvatore.floccari@hu-berlin.de}}

\noindent Lie Fu\\
\noindent{Universit\'e de Strasbourg, Institut de recherche mathématique avancée (IRMA) and Institut Universitaire de France (IUF) } \\
\medskip \noindent{\texttt{lie.fu@math.unistra.fr}}
\end{document}